\documentclass[11pt,a4paper]{article}
\usepackage[margin=23mm]{geometry}
\usepackage[T1]{fontenc}
\usepackage{lmodern,microtype,amsmath,amssymb,amsthm,mathtools,booktabs}
\usepackage[hidelinks]{hyperref}
\newtheorem{theorem}{Theorem}[section]
\newtheorem{lemma}[theorem]{Lemma}
\newtheorem{corollary}[theorem]{Corollary}
\newtheorem{proposition}[theorem]{Proposition}
\theoremstyle{remark}
\newcommand{\scx}{\chi'_s}
\newcommand{\slx}{\chi'_{s,\ell}}
\newcommand{\F}{\overline{G}^{\,b}}
\newcommand{\pos}[1]{\left[#1\right]_+}
\allowdisplaybreaks[2]
\makeatletter
\g@addto@macro\normalsize{%
  \setlength{\abovedisplayskip}{7pt plus 2pt minus 3pt}%
  \setlength{\belowdisplayskip}{7pt plus 2pt minus 3pt}%
  \setlength{\abovedisplayshortskip}{3pt plus 2pt}%
  \setlength{\belowdisplayshortskip}{5pt plus 2pt minus 2pt}%
}
\makeatother
\title{Compatibility Bounds for Strong Edge-Colouring\\of Bipartite Graphs}
\author{Xiaolei Lu \quad Yong-De Feng$^{*}$\\[3pt]\small College of Mathematics and Systems Science, Xinjiang University, Urumqi 830017, China\\\small $^{*}$Corresponding author: \texttt{ydfengxj@163.com}}
\date{}
\begin{document}
\maketitle
\begin{abstract}
Every biregular bipartite graph of density greater than $1/2$ satisfies the Brualdi--Quinn Massey bound $\chi'_s(G)\le ab$, where $a,b$ are the side degrees. More generally, for a nonempty noncomplete biregular graph with shore sizes $m,n$, $N$ edges and $r=\max\{m-b,n-a\}$, we prove $\chi'_s(G)\le\lfloor N(r+1)/(2r+1)\rfloor$. The proof constructs a regular spanning subgraph of the compatibility graph and partitions its vertices into edges, triangles and singletons. The leading coefficient $1/(2\rho)$ relative to $ab$ is attained at densities $\rho=1-1/k$ for integers $k\ge2$; density $1/2$ obstructs a uniform strict saving. We also obtain an exact decomposition over bipartite complement components and the finite product bound whenever at least two components contain edges. For densities bounded away from zero and one, vanishing centred codegree energy gives a logarithmic product saving. Local rectangle bounds yield subproduct list colouring and an asymmetric extension of fixed-biclique-free bounds.
\end{abstract}

\section{Introduction}
A strong edge-colouring partitions the edges of a graph into induced matchings. Its minimum number of colours is the strong chromatic index $\scx(G)=\chi(L(G)^2)$. For a bipartite graph $G=(A,B;E)$ let
\[
 a=\max_{x\in A}d(x),\qquad b=\max_{y\in B}d(y),\qquad m=|A|,\quad n=|B|,\quad N=|E|.
\]
The Brualdi--Quinn Massey conjecture \cite{bqm} asserts $\scx(G)\le ab$, with equality for complete bipartite graphs. It holds when one side maximum degree is at most two \cite{nak} or three \cite{hyz}. Asymptotic estimates include $1.676ab$ \cite{hao} and $1.6255\Delta^2$ for bipartite graphs, where $\Delta=\max\{a,b\}$, with an asymmetric counterpart at fixed degree ratios \cite{davey}. The recent preprint of Luo, Yu and Zhou \cite{lyz} reports the fractional product bound and $\scx(G)\le(1+o(1))ab$ as $\max\{a,b\}\to\infty$. We seek finite product bounds and strict savings under explicit structural hypotheses. For comparison, Bi et al.\ \cite{bi} obtain a logarithmic saving for fixed-biclique-free graphs in terms of the maximum degree.

Let $Q=L(G)^2$ and $H=\overline Q$, the compatibility graph on $E(G)$: adjacent vertices of $H$ represent edges forming an induced matching in $G$. Write $\rho=N/(mn)$. We write $\slx(G)=\chi_\ell(Q)$ for the list strong chromatic index. All logarithms are natural. All graphs are finite and simple; $\F$ denotes the bipartite complement, $[z]_+=\max\{z,0\}$, and $N_G(x)$ denotes the neighbourhood of $x$. We assume $N>0$ unless otherwise stated. Empty edge sets have strong chromatic index zero.

Our principal result proves the finite product bound for every biregular graph of density greater than $1/2$. Its quantitative form comes from a regular compatibility construction and the Gallai--Edmonds structure theorem. For a nonempty noncomplete biregular graph, let $h_A$ be the smallest positive value of $|N_G(x)\setminus N_G(x')|$ for $x,x'\in A$; define $h_B$ symmetrically. Both exist, since identical neighbourhoods on one shore would force completeness by positive biregularity.
\begin{theorem}[Finite density bound]\label{thm:main}
Let $G$ be nonempty, noncomplete and biregular, and set $r=\max\{m-b,n-a\}$ and $R=\max\{h_A(m-b),h_B(n-a)\}$. If $\rho>1/2$, then $\scx(G)\le ab$. More generally, $R\ge r\ge1$ and
\begin{equation}\label{eq:multiple}
 \scx(G)\le\left\lfloor\frac{N(R+1)}{2R+1}\right\rfloor\le\left\lfloor\frac{N(r+1)}{2r+1}\right\rfloor.
\end{equation}
In particular,
\begin{equation}\label{eq:mainrho}
 \scx(G)\le\frac{ab}{2\rho}\left(1+\frac1{2r+1}\right).
\end{equation}
If $h_A\ge\delta n$ or $h_B\ge\delta m$ for some $\delta>0$, then
\begin{equation}\label{eq:additive}
 \scx(G)\le\frac{ab}{2\rho}+\frac{\rho}{4\delta(1-\rho)}.
\end{equation}
For fixed $\rho>1/2$, the leading coefficient $1/(2\rho)$ is strictly less than one as $r\to\infty$. Complete bipartite graphs satisfy the product bound with equality.
\end{theorem}
The finite product theorems concern ordinary strong edge-colouring. Section~2 proves the main theorem, the complement decomposition and sharpness, followed by moment estimates and an irregular extension. Section~3 obtains larger colour classes from a compatibility estimate that survives every deletion of previously coloured edges. Section~4 instead bounds conflicts inside neighbourhoods to obtain logarithmic colour savings.

\section{Finite compatibility bounds}
For distinct $x,x'\in A$ set
\[
 c_{xx'}=|N_G(x)\cap N_G(x')|,\quad p_{xx'}=d(x)-c_{xx'},\quad q_{xx'}=d(x')-c_{xx'}.
\]
Although $p_{xx'}$ and $q_{xx'}$ depend on the order of the pair, their product and sum do not. All compatible pairs having left endpoints $x,x'$ form a complete bipartite subgraph of $H$ between the edge sets incident with $x$ and $x'$ in their respective exclusive neighbourhoods. Distinct unordered pairs $\{x,x'\}$ give edge-disjoint subgraphs of $H$ (not necessarily vertex-disjoint).
\begin{lemma}[Regular clique packing]\label{lem:regularpacking}
Every simple $d$-regular graph $J$ of order $M$, with $d\ge1$, admits a partition into singletons, edges and triangles with at most
\[
 \left\lfloor\frac{M(d+1)}{2d+1}\right\rfloor
\]
parts.
\end{lemma}
\begin{proof}
Use the Gallai--Edmonds decomposition $(D,S,C)$ of $J$ \cite{lovaszplummer}: $D$ consists of vertices exposed by some maximum matching, $S=N_J(D)\setminus D$, and $C=V(J)\setminus(D\cup S)$. Every component of $J[D]$ is factor-critical, $J[C]$ has a perfect matching, and there is a matching of all vertices of $S$ to distinct components of $J[D]$ (with adjacency meaning at least one edge to that component).

For a component $K$ of $J[D]$ of odd order $t$, call it good if $\Delta(K)>(t-1)/2$. Choose a vertex $v$ witnessing this inequality and a perfect matching of $K-v$. Since $v$ has more neighbours than the number of matched pairs, it is adjacent to both ends of one matched edge. Replacing that pair and $v$ by a triangle partitions $K$ into one triangle and $(t-3)/2$ edges, hence $(t-1)/2$ parts.

A component that is not good and has $t\le2d-1$ sends at least
\[
 dt-2|E(K)|\ge t\bigl(d-(t-1)/2\bigr)=d+(t-1)(d-t/2)\ge d
\]
edges to $S$. For any collection of such components, their combined neighbourhood in $S$ has size at least the number of components, since each vertex of $S$ has degree $d$. Hall's theorem therefore matches all these components to distinct vertices of $S$. In the bipartite incidence graph between $S$ and the components of $J[D]$, augment this matching until it is maximum. An augmenting path leaves every previously matched vertex matched, and the Gallai--Edmonds theorem ensures that the maximum size is $|S|$. Thus we may match all of $S$ while also covering every non-good component of order at most $2d-1$.

For each matched component, choose a vertex incident with its assigned vertex of $S$ and pair them; factor-criticality provides a perfect matching of the remaining component vertices. Use a perfect matching on $J[C]$. For each unmatched good component use the triangle partition above; for each other unmatched component use a near-perfect matching and one singleton. The latter components have order at least $2d+1$, so their number $\ell$ is at most $M/(2d+1)$. The total number of parts is at most $(M+\ell)/2$ (each unmatched good component in fact saves an additional half relative to $M/2$). The claimed integer bound follows.
\end{proof}

\begin{proof}[Proof of Theorem~\ref{thm:main}]
In each nonempty exclusive-neighbourhood block for $\{x,x'\}\subset A$, both shores have the same size $p=p_{xx'}=q_{xx'}\ge h_A$. The complete bipartite graph $K_{p,p}$ admits $p$ edge-disjoint perfect matchings (for example, use the cyclic shifts of labels modulo $p$). Retain $h_A$ of them. Empty blocks contribute no edges. In the union of the retained matchings, every vertex $xy\in E(G)$ has exactly $h_A$ neighbours for each $x'\notin N_G(y)$, and none for any other $x'$. These neighbours are distinct, both within each block and across different blocks. Hence the union is a spanning $h_A(m-b)$-regular subgraph of $H$. Reversing shores gives a spanning $h_B(n-a)$-regular subgraph. Every clique is an induced matching of $G$. Apply Lemma~\ref{lem:regularpacking} to the subgraph of degree $R$ to get \eqref{eq:multiple}. Since $N=ab/\rho$ and $R\ge r$, \eqref{eq:mainrho} follows.

Since $b=\rho m$ and $a=\rho n$, either separation assumption gives $R\ge\delta(1-\rho)mn$. Using $\scx(G)\le N/2+N/(2(2R+1))$ and $N=\rho mn$ yields \eqref{eq:additive}. To prove the finite product assertion, assume $\rho>1/2$ and put $z=2b-m$. Then $1\le z<m$, $r\ge m-b$, and
\[
 (2\rho-1)(2r+1)\ge\frac{z(m-z+1)}{m}
 =1+\frac{(z-1)(m-z)}{m}\ge1.
\]
Consequently $1+1/(2r+1)\le 2\rho$, and \eqref{eq:mainrho} yields $\scx(G)\le ab$. \end{proof}

When $r=1$, the one-matching construction itself is a perfect matching, giving $\scx(G)\le N/2$. Equation~\eqref{eq:additive} has bounded additive error for fixed $\rho,\delta$, as in uniform blow-ups of a fixed noncomplete biregular graph.

\begin{lemma}[Pairing certificate]\label{lem:pair}
For every spanning subgraph $J$ of $H$, with $\Delta(J)=D_J$, one has
\begin{equation}\label{eq:pair}
 \scx(G)\le N-\nu(J)\le N-\left\lceil\frac{|E(J)|}{D_J+1}\right\rceil.
\end{equation}
Moreover, if every induced matching of $G$ has size at most two, then $\scx(G)=N-\nu(H)$.
\end{lemma}
\begin{proof}
Assign a fresh colour to each matched pair of edges of $G$ and to each unmatched edge. Vizing's theorem \cite{vizing} partitions the edges of $J$ into at most $D_J+1$ matchings, so a largest one has at least the indicated size. If all colour classes have size at most two, any colouring saves exactly one colour for each two-edge class, and these classes form a matching in $H$.
\end{proof}

\subsection*{Complement components as exact compatibility blocks}
Let the nontrivial components of $\F$ be $F_1,\dots,F_k$, with shores $P_i,R_i$ of sizes $p_i,q_i$. Vertices isolated in $\F$ are universal to the opposite shore of $G$. Let $U$ count the edges of $G$ with at least one such endpoint, and let $G_i=G[P_i\cup R_i]$. For $i<j$, let $D_{ij}$ be the compatibility graph between the two complete cross-blocks $P_i\times R_j$ and $P_j\times R_i$.
\begin{theorem}[Exact component decomposition]\label{thm:component}
With the above notation,
\begin{equation}\label{eq:component}
 \scx(G)=U+\sum_i\scx(G_i)+\sum_{i<j}(p_iq_j+p_jq_i-\nu(D_{ij})).
\end{equation}
If $k\ge2$, then $\scx(G)\le ab$ without any assumption on the strong chromatic indices of the $G_i$.
\end{theorem}
\begin{proof}
Universal-endpoint edges are isolated vertices of $H$ and each costs one colour. For all other edges, compatibility between an edge in block $(i,j)$ and one in block $(h,\ell)$ requires $i=\ell$ and $h=j$, since a missing cross-pair must lie inside one complement component. An internal block therefore has no compatible edge outside itself. A pair of reciprocal off-diagonal blocks gives a bipartite induced subgraph of $H$ with no edges to the other parts and no compatibility within either block. Each induced matching there has size at most two, so Lemma~\ref{lem:pair} gives its exact cost. No colour can meet two of these parts, proving \eqref{eq:component}.

For the product estimate, first remove all universal vertices. Write $P=\sum_i p_i$, $R=\sum_i q_i$, and let $q$ and $p$ be the minimum degrees in the remaining complement on its left and right shores, respectively. Then $q,p>0$ and the actual degrees of the remaining original graph $G'$ have maxima $a'=R-q$ and $b'=P-p$. Set $c=pq$, $f_i=|E(F_i)|$. Choose a largest subgraph of $F_i$ having degree at most $q$ on $P_i$ and at most $p$ on $R_i$, and denote its edge count by $t_i$. We have
\begin{equation}\label{eq:trim}
 t_i\ge\max\{c,p_iq+q_ip-f_i\}.
\end{equation}
Indeed, select $p$ vertices of $P_i$ and $q$ incident edges at each; this gives $c$ edges respecting both caps. For the second estimate, trim all left degrees to $q$, deleting $f_i-p_iq$ edges. Subsequent right-degree trimming deletes at most $\sum_{y\in R_i}(d_{F_i}(y)-p)=f_i-q_ip$ edges: left trimming cannot increase any right degree.

The trimmed missing edges in $F_i$ and $F_j$ give $t_it_j$ edges of $D_{ij}$: each pair of missing edges specifies exactly one pair of reciprocal original edges. The degree in this bipartite subgraph is at most $c$ by the two caps. K\H{o}nig's edge-colouring theorem gives $\nu(D_{ij})\ge t_it_j/c$. Giving individual colours to internal edges and using the reciprocal matchings therefore yields
\[
 a'b'-\scx(G')\ge\sum_{i<j}t_it_j/c-\sum_i t_i+c.
\]
Here we used $N'-(R-q)(P-p)=\sum_i(p_iq+q_ip-f_i)-c\le\sum_i t_i-c$, with $N'=|E(G')|$. Put $u_i=t_i-c\ge0$. Expansion gives the lower bound
\begin{equation}\label{eq:slack}
 \frac{(k-1)(k-2)}{2}c+(k-2)\sum_i u_i+\frac{1}{c}\sum_{i<j}u_iu_j\ge0.
\end{equation}
This proves the product estimate for $G'$ when $k\ge2$.

Finally, if there are $p_0>0$ universal left vertices and no universal right vertices, the extra cost is $p_0R$, while the full product is $R(b'+p_0)\ge a'b'+p_0R$. The right-only case is symmetric. If both shores contain universal vertices, the product equals the total number of possible cross-pairs and the estimate follows from $\scx(G)\le N$. This proves the claim.
\end{proof}

When each $F_i$ is complete bipartite, $G_i$ has no edges, and $D_{ij}$ is complete bipartite. Equation~\eqref{eq:component} becomes
\begin{equation}\label{eq:exactblock}
 \scx(G)=U+\sum_{i<j}\max\{p_iq_j,p_jq_i\}.
\end{equation}
For $k\ge3$ and no universal vertices, \eqref{eq:slack} gives a strict quantitative saving at least $(k-1)(k-2)pq/2$. Thus this finite result complements the density theorem even when the graph is irregular and its overall density is below $1/2$.

\subsection*{Sharpness}
\begin{proposition}[Threshold obstruction and sharp densities]\label{prop:sharp}
The density threshold $1/2$ cannot be decreased for a strict uniform asymptotic product saving throughout the interval of larger fixed densities. For every integer $k\ge2$, there are biregular graphs of fixed density $\rho=1-1/k$ with arbitrarily large side degrees and $\scx(G)=ab/(2\rho)$.
\end{proposition}
\begin{proof}
The disjoint union of two copies of $K_{d,d}$ has density $1/2$ and strong chromatic index $d^2=ab$: each component needs $d^2$ colours and the palettes can be reused. Even restricting to connected graphs does not remove the asymptotic obstruction. For $d\ge2$, remove one edge from each copy and replace them by two crossed edges, preserving degrees. The resulting graph is connected and retains a complete $K_{d-1,d}$ subgraph. Its strong chromatic index is at least $d(d-1)=(1-o(1))ab$.

For the exact densities, take $k$ equal blocks of size $p$ on the left and $k$ blocks of size $q$ on the right, with all cross-edges except between identically indexed blocks. Then $m=kp$, $n=kq$, $a=(k-1)q$, $b=(k-1)p$. Equation~\eqref{eq:exactblock} gives $\scx(G)=\binom k2 pq=ab/(2\rho)$. Taking $p,q\to\infty$ proves the assertion. These graphs contain complete bipartite subgraphs of unbounded size and many four-cycles; no fixed-biclique-free hypothesis can hold on this sequence.
\end{proof}

As an example with connected complement, take the bipartite complement of the Fano incidence graph, with shores indexed by $\mathbb Z_7$ and $xy\in E$ if $y-x\notin\{0,1,3\}$ modulo seven. Replace each vertex by $h$ independent clones and each edge by a complete cross-block. Both the graph and its complement are connected: on each shore any two distinct base vertices have a common neighbour, as follows for the complement from the difference set $\{0,1,3\}$, and for the original graph from its degree four on seven vertices. All clone blocks are nonempty. Here $m=n=7h$, $a=b=4h$, $r=3h$, $h_A=h_B=2h$, $R=6h^2$ and $N=28h^2$. Theorem~\ref{thm:main} gives
\[
 \scx(G)\le\left\lfloor14h^2+\frac{14h^2}{12h^2+1}\right\rfloor=14h^2+1.
\]
This density $4/7$ is below the threshold $2/3$ of the unrefined second-moment estimate and the complement does not decompose into multiple components. Each edge block contains $K_{h,h}$. 

\subsection*{Moment identities and degree variation}
\begin{lemma}[Compatibility identities]\label{lem:moments}
For any bipartite graph,
\begin{align}
 |E(H)|&=\sum_{\{x,x'\}\subset A}p_{xx'}q_{xx'},\label{eq:exact}\\
 d_H(xy)&=e_G(A\setminus N_G(y),B\setminus N_G(x)).\label{eq:rect}
\end{align}
For $m\ge2$ let
\[
 S_B=\sum_{y\in B}d(y)(m-d(y)),\qquad
 V_A=\sum_{x\in A}(d(x)-N/m)^2,
\]
and set $W_A=\sum_{\{x,x'\}}(p_{xx'}+q_{xx'}-S_B/\binom m2)^2$. Then
\begin{equation}\label{eq:generalidentity}
 |E(H)|=\frac{S_B^2}{2m(m-1)}-\frac{mV_A}{4}+\frac{W_A}{4}.
\end{equation}
\end{lemma}
\begin{proof}
In the exclusive-neighbourhood subgraph corresponding to $\{x,x'\}$ there are $p_{xx'}q_{xx'}$ edges, proving \eqref{eq:exact}. An edge compatible with $xy$ has its left endpoint outside $N_G(y)$ and its right endpoint outside $N_G(x)$; conversely, every edge in that rectangle is compatible. This proves \eqref{eq:rect}.

For each $y$, the number of unordered pairs $\{x,x'\}$ for which $y$ is adjacent to exactly one vertex equals $d(y)(m-d(y))$. Consequently $\sum(p+q)=S_B$. Also $p-q=d(x)-d(x')$ and $\sum_{\{x,x'\}}(d(x)-d(x'))^2=mV_A$. Expanding $4pq=(p+q)^2-(p-q)^2$ and using the definition of $W_A$ gives \eqref{eq:generalidentity}.
\end{proof}

If $c_4(xy)$ is the number of four-cycles containing $xy$, then
\begin{equation}\label{eq:four}
 d_Q(xy)=\sum_{u\in N_G(y)\setminus\{x\}}d(u)+\sum_{v\in N_G(x)\setminus\{y\}}d(v)-c_4(xy),
 \qquad d_H(xy)=N-1-d_Q(xy).
\end{equation}
Indeed the conflicting edges other than $xy$ are incident with one of the two displayed neighbourhoods; an edge incident with both is counted twice and determines one four-cycle. Thus \eqref{eq:rect} and \eqref{eq:four} describe the same local structure from opposite sides.

\begin{theorem}[Exclusive-neighbourhood matching]\label{thm:exclusive}
For each unordered pair $\{x,x'\}\subset A$, choose a maximum matching between the $p_{xx'}$ and $q_{xx'}$ exclusive-neighbourhood edges in the corresponding complete bipartite subgraph of $H$. Let $J_A$ be the union of these matchings, retaining all vertices of $H$. Put
\[
 L_A=\sum_{\{x,x'\}\subset A}|d(x)-d(x')|,\qquad R_B=\max_{y\in B:d(y)>0}(m-d(y)).
\]
Then
\begin{equation}\label{eq:balanced}
 |E(J_A)|=\frac{S_B-L_A}{2},\qquad
 d_{J_A}(xy)\le m-d(y),
\end{equation}
and hence
\begin{equation}\label{eq:arbitrary}
 \scx(G)\le N-\left\lceil\frac{S_B-L_A}{2(R_B+1)}\right\rceil.
\end{equation}
If all vertices of $A$ have the same degree, then $d_{J_A}(xy)=m-d(y)$ for every $xy\in E$.
\end{theorem}
\begin{proof}
For each pair the chosen matching has size $\min\{p,q\}=(p+q-|d(x)-d(x')|)/2$. Different pairs contribute distinct edges of $J_A$, so summing and using Lemma~\ref{lem:moments} yields the edge count. A vertex $xy$ of $J_A$ can participate in a chosen matching involving $x,x'$ only if $x'\notin N_G(y)$. In each such matching it participates at most once. This proves the degree bound.

If the left degrees are all equal, then $p=q$ for every row pair, and the chosen matching saturates both shores of its exclusive-neighbourhood subgraph. For each $x'\notin N_G(y)$, the edge $xy$ belongs to that subgraph and receives exactly one neighbour in the chosen matching. Different $x'$ produce different neighbours because their left endpoints differ. This proves equality in the degree bound. Apply Lemma~\ref{lem:pair} with $J=J_A$ to obtain \eqref{eq:arbitrary}.
\end{proof}

Interchanging shores gives a second certificate; the two savings need not add. Since $L_A\le\sqrt{\binom m2\,mV_A}$, this estimate also controls degree variation.

The same identities yield a second-moment certificate. For $m\ge2$ put $D_* =\max_{xy\in E}(m-d(y))(n-d(x))$. Lemma~\ref{lem:pair}, \eqref{eq:generalidentity} and $\Delta(H)\le D_*$ give
\begin{equation}\label{eq:momentbound}
 \scx(G)\le N-\left\lceil\frac{\pos{S_B^2/(2m(m-1))-mV_A/4+W_A/4}}{D_*+1}\right\rceil.
\end{equation}
One may omit $W_A/4$ or use the exact $\Delta(H)$ from \eqref{eq:rect}. For noncomplete biregular $G$, let $D=(m-b)(n-a)>0$, $\bar c=a(b-1)/(m-1)$ and $\mathcal V_A=\sum_{\{x,x'\}}(c_{xx'}-\bar c)^2$. Since $\sum c_{xx'}=n\binom b2$ and $ma=nb$,
\begin{equation}\label{eq:regularmoment}
 |E(H)|=\binom m2(a-\bar c)^2+\mathcal V_A
 =\frac{m}{m-1}\frac{abD}{2}+\mathcal V_A.
\end{equation}
Writing $\lambda=\Delta(H)/D$ and $\xi=\mathcal V_A/(abD)$ gives
\begin{equation}\label{eq:joint}
 \frac{\scx(G)}{ab}\le \frac1\rho-\frac{m/(2(m-1))+\xi}{\lambda+1/D},
 \qquad \lambda\ge\rho\left(\frac m{m-1}+2\xi\right).
\end{equation}
The second inequality follows from $2|E(H)|\le N\Delta(H)$. Discarding the variance and using $\lambda\le1$ gives $1/\rho-1/2+o(1)$ at fixed density as both shores grow; Theorem~\ref{thm:main} improves this coefficient to $1/(2\rho)$.

\begin{corollary}[Robustness under degree variation]\label{cor:robust}
Suppose $0<\rho<1$, $0\le\varepsilon<\min\{\rho,1-\rho\}$, $N=\rho mn$, and all normalized degrees lie in the intervals
\[
 \rho-\varepsilon\le d(x)/n\le\rho+\varepsilon,\qquad
 \rho-\varepsilon\le d(y)/m\le\rho+\varepsilon.
\]
For fixed $\rho,\varepsilon$, along any such sequence with $m\to\infty$, one has
\begin{equation}\label{eq:robust}
 \frac{\scx(G)}{ab}\le \frac1\rho\left(1-\frac{\pos{1-\rho-\varepsilon-\varepsilon/\rho}}{2(1-\rho+\varepsilon)}\right)+o(1).
\end{equation}
The analogous limit holds when $n\to\infty$ by symmetry. In particular every fixed $\rho>1/2$ admits a positive tolerance $\varepsilon$ for which the right-hand leading coefficient is strictly less than one.
\end{corollary}
\begin{proof}
We have $S_B\ge N m(1-\rho-\varepsilon)$, $L_A\le\varepsilon nm(m-1)$ and $R_B\le m(1-\rho+\varepsilon)$. Substitute into \eqref{eq:arbitrary}, using $S_B-L_A\ge0$ and omitting the ceiling. Also $a\ge\rho n$, $b\ge\rho m$, so $N/(ab)\le1/\rho$. Divide by $ab$ and take the limit. The coefficient is continuous in $\varepsilon$ at zero, where it equals $1/(2\rho)$.
\end{proof}

\section{Centred codegree energy and large induced matchings}
To pack induced matchings larger than pairs, we need a compatibility estimate valid in every residual edge set of the original graph.

Let $P$ be the $m$ by $n$ zero-one incidence matrix of $G$, let $\rho=N/(mn)\in(0,1)$, put $q=1-\rho$, and set $C=P-\rho\mathbf{1}_{m\times n}$. Define
\begin{equation}\label{eq:energy}
 \gamma=\frac{\|C\|_{\rm op}}{\sqrt{mn}},\qquad
 \mathcal E_A=\frac{\|CC^{\mathsf T}\|_F^2}{m^2n^2}
 =\frac{\sum_{x,x'\in A}(c_{xx'}-\rho d(x)-\rho d(x')+\rho^2 n)^2}{m^2n^2},
\end{equation}
where $c_{xx}=d(x)$, $\|\cdot\|_{\rm op}$ is the Euclidean operator norm, and $\|\cdot\|_F$ is the Frobenius norm. The singular-value identity gives $\gamma^4\le\mathcal E_A$. The analogous energy on $B$ is identical, since $CC^{\mathsf T}$ and $C^{\mathsf T}C$ have the same nonzero eigenvalues. For biregular graphs, expanding the diagonal terms and using the mean codegree in Section~2 gives the exact relation
\begin{equation}\label{eq:energyvar}
 \mathcal E_A=\frac{2\mathcal V_A}{m^2n^2}+\frac{\rho^2(1-\rho)^2}{m-1}.
\end{equation}
Indeed the centred codegree is $c_{xx'}-\rho^2 n$; its mean off the diagonal is $-\rho(1-\rho)n/(m-1)$ and each diagonal term is $\rho(1-\rho)n$. Thus the parameter is a centred version of the same codegree second moment, not a separate restriction on the presence of small subgraphs.

\begin{lemma}[Hereditary compatibility estimate]\label{lem:hereditary}
For every nonempty $S\subseteq E(G)$, the induced subgraph of the fixed compatibility graph $H$ satisfies
\begin{equation}\label{eq:hereditary}
 2e(H[S])\ge q^2|S|^2-(1+q)\gamma mn|S|.
\end{equation}
\end{lemma}
\begin{proof}
Let $Z$ be the zero-one matrix of $S$ and $F=\mathbf{1}-P=q\mathbf{1}-C$ the missing-edge matrix. The ordered count of compatible pairs is exactly
\[
 2e(H[S])=\sum_{x,x'\in A}\sum_{y,y'\in B} Z_{xy}Z_{x'y'}F_{xy'}F_{x'y}.
\]
The terms for coincident endpoints vanish, since $Z$ is supported on $P$. Replace $F_{xy'}$ by $q$ and then $F_{x'y}$ by $q$. In the first replacement, for fixed $x',y$, the absolute error in the inner sum is at most
\[
 |Z_{\cdot y}^{\mathsf T} C Z_{x'\cdot}^{\mathsf T}|\le
 \|C\|_{\rm op}\|Z_{\cdot y}\|_2\|Z_{x'\cdot}\|_2,
\]
because the remaining factor $F_{x'y}$ lies in $[0,1]$. Here the column and row of $Z$ are regarded as vectors of the indicated sizes. Summing and applying Cauchy--Schwarz twice bounds the absolute error by
\[
 \|C\|_{\rm op}\sqrt{n|S|}\sqrt{m|S|}=\gamma mn|S|.
\]
For the second replacement, fix $x,y'$ instead; the same estimate is multiplied by $q$. The resulting expression is $q^2|S|^2$. Subtracting the two error bounds proves \eqref{eq:hereditary}. All missing edges are tested in $G$ itself, so deleting previously coloured edges cannot create a spurious compatibility.
\end{proof}

\begin{theorem}[Finite large-class certificate]\label{thm:energy}
Let $0<\beta<q^2$ and let $k\ge2$ be an integer. Put
\begin{equation}\label{eq:threshold}
 T_k=\frac{(1+q)\gamma mn}{q^2-\beta}\,\beta^{-(k-2)}.
\end{equation}
Then
\begin{equation}\label{eq:energybound}
 \scx(G)\le\min\left\{N,\ \frac Nk+\left(1-\frac1k\right)T_k\right\}.
\end{equation}
The same bound holds with $\gamma$ replaced by $\mathcal E_A^{1/4}$.
\end{theorem}
\begin{proof}
Set $T_2=(1+q)\gamma mn/(q^2-\beta)>0$. By Lemma~\ref{lem:hereditary}, any set $S$ of size at least $T_2$ has a vertex of $H[S]$ with at least $\beta|S|$ neighbours there. Starting with $|S|\ge T_k$, choose one such vertex and restrict to its neighbours. After $j\le k-2$ selections the remaining set has size at least $\beta^j|S|\ge T_2$, and every remaining vertex is adjacent to each selected one. At the last step select an adjacent pair in the remaining set, which exists since the average degree there is positive. This constructs a $k$-clique of $H[S]$, or equivalently a $k$-edge induced matching of $G$ contained in $S$.

Repeatedly remove such a clique from the remaining vertex set of $H$, assigning it one fresh colour, until the remaining size $s$ is less than $T_k$. If $T_k>N$ the same statement holds without any removal. Give each residual edge its own colour. The number of colours is $(N-s)/k+s$, which proves \eqref{eq:energybound}; the individual-edge bound $N$ is always available. Finally $\gamma\le\mathcal E_A^{1/4}$, and increasing the threshold can only weaken the bound.
\end{proof}

\begin{corollary}[Logarithmic saving at positive density]\label{cor:energy}
Along any sequence with $\rho$ bounded away from $0$ and $1$ and $\gamma\to0$,
\begin{equation}\label{eq:energyspectral}
 \scx(G)\le (2\log(1/q)+o(1))\frac{N}{\log(1/\gamma)}.
\end{equation}
In particular, if $\mathcal E_A\to0$, then
\begin{equation}\label{eq:energyasymptotic}
 \scx(G)\le\left(\frac{8\log(1/(1-\rho))}{\rho}+o(1)\right)
 \frac{ab}{\log(1/\mathcal E_A)}=o(ab).
\end{equation}
No regularity or aspect-ratio assumption is needed.
\end{corollary}
\begin{proof}
Write $L=\log(1/\gamma)$ and take $\beta=q^2(1-L^{-1/2})$ and
\[
 k=2+\left\lfloor\frac{L-3\log L}{\log(1/\beta)}\right\rfloor
\]
for sufficiently large $L$. Then $k\sim L/(2\log(1/q))$, uniformly for the specified densities. Also $\beta^{-(k-2)}\le e^L/L^3$, so $T_k=O(mn/L^{5/2})=o(N/L)$. Substitution into \eqref{eq:energybound} proves \eqref{eq:energyspectral}. Since $\gamma\le\mathcal E_A^{1/4}$ and $N\le ab/\rho$, the energy conclusion follows.
\end{proof}

The finite theorem also gives a quantitative necessary condition for a positive product coefficient. For any $c>0$ and integer $k>1/(c\rho)$, if $\scx(G)\ge c ab$, then \eqref{eq:energybound} implies
\begin{equation}\label{eq:energyinverse}
 \mathcal E_A^{1/4}\ge\gamma\ge
 \frac{\rho(q^2-\beta)\beta^{k-2}}{(1+q)(1-1/k)}\left(c\rho-\frac1k\right).
\end{equation}
Here $\scx(G)/N\ge c\rho$ was used. Thus, when $\rho$ stays bounded away from both zero and one, a sequence with a product coefficient bounded away from zero must retain nonvanishing centred codegree energy. This is a necessary condition, not a converse or a classification of extremizers.

For an explicit family below the density threshold $1/2$, fix a prime $p\ge3$ and let both shores be the nonzero vectors of $\mathbb F_p^d$, joining $x$ and $y$ if $x\cdot y=1$. Then $m=n=p^d-1$, $a=b=p^{d-1}$ and $\rho\to1/p$. Linearly independent rows have codegree $p^{d-2}$; distinct proportional rows have codegree zero. There are $O(m)$ ordered pairs of proportional rows (including the diagonal), and their centred codegrees have size $O(m)$. The centred codegree of every other pair is $p^{d-2}-a^2/m=O(1)$. Hence $\mathcal E_A=O(1/m)$ by \eqref{eq:energy}. Corollary~\ref{cor:energy} proves $\scx(G)=O(ab/\log m)$. This family has $\Omega(m^4)$ four-cycles by counting independent row pairs and choosing two common neighbours. It contains bicliques with both shores growing: take vectors with first coordinate one and the remaining coordinates in two complementary coordinate subspaces, of dimensions $\lfloor(d-1)/2\rfloor$ and $\lceil(d-1)/2\rceil$, respectively. It is not covered by any fixed-biclique-free assumption. Nor does its local rectangle density tend to zero: averaging over sets of sizes $2b$ and $2a$ (which fit for large $d$) shows that the parameter $\eta$ defined below is at least $\rho$. Logarithmic colourings of dense random graphs were studied in \cite{fks}; the random bipartite product bound is also considered in \cite{davey}. The contribution here is a deterministic residual-set certificate in terms of centred codegrees, with no aspect-ratio assumption.

\section{Local rectangles and forbidden subgraphs}
Global pairing becomes less effective when $N/(ab)$ is very large. In that regime we use $Q=\overline H$ and the same missing-cross-pair criterion locally. Define
\begin{equation}\label{eq:eta}
 \eta=\frac{1}{4ab}\max_{\substack{X\subseteq A,\ |X|\le2b\\Y\subseteq B,\ |Y|\le2a}}e_G(X,Y).
\end{equation}
For $N>0$, $1/(4ab)\le\eta\le1$.
\begin{lemma}[Weighted rectangle compression]\label{lem:rectangle}
For every edge $e$ of $G$,
\begin{equation}\label{eq:sparse}
 e(Q[N_Q(e)])\le4a^2b^2\eta,
 \qquad \Delta(Q)\le2ab.
\end{equation}
\end{lemma}
\begin{proof}
The degree estimate follows from \eqref{eq:four}. Fix $S=N_Q(e)$, and let $w_A(x)$ and $w_B(y)$ count edges of $S$ incident with $x$ and $y$. Then $0\le w_A(x)\le a$, $0\le w_B(y)\le b$, and each sum of weights equals $|S|\le2ab$. Every unordered conflicting pair of edges of $S$ has a witness $xy\in E$ with one of the edges incident with $x$ and the other with $y$. This remains true if they share an endpoint, by using one of the two edges as a witness. Consequently
\[
 e(Q[S])\le\sum_{xy\in E}w_A(x)w_B(y).
\]
Normalize the weights by $a$ and $b$, obtaining vectors in $[0,1]^A$ and $[0,1]^B$ with coordinate sums at most $2b$ and $2a$. For fixed second vector the linear objective is maximized by selecting the at most $2b$ largest nonnegative coefficients, i.e., a zero-one first vector. For this first vector the same argument produces a zero-one second vector supported on at most $2a$ coordinates. Thus the bilinear expression is at most $ab$ times the maximum in \eqref{eq:eta}, proving \eqref{eq:sparse}.
\end{proof}
\begin{theorem}[Local rectangle list bound]\label{thm:sparse}
Along any sequence of nonempty bipartite graphs with $\eta\to0$,
\begin{equation}\label{eq:list}
 \slx(G)\le(2+o(1))\frac{ab}{\log\min\{2ab,1/\eta\}}=o(ab).
\end{equation}
\end{theorem}
\begin{proof}
The local-sparsity list-colouring bound of Hurley and Pirot \cite[Corollary 1]{hp} states that a graph of maximum degree at most $D$ whose neighbourhoods span at most $D^2/f$ edges has list chromatic number at most $(1+o(1))D/\log\min\{D,f\}$ as $f\to\infty$ (with $f\le D^2+1$). If necessary, pad the graph with leaves at each vertex to achieve maximum degree $D$; its original neighbourhood edge counts are unchanged and the new leaves have independent neighbourhoods. Apply this result to $Q$ with $D=2ab$ and $f=1/\eta$. Since $\eta\ge1/(4ab)$, $f\le4ab\le D^2+1$. Equation~\eqref{eq:sparse} verifies the hypothesis. Also $ab\to\infty$ because $\eta\to0$. The equality of list strong edge-colouring and list colouring of $Q$ finishes the proof.
\end{proof}

\begin{corollary}[Growing forbidden bicliques]\label{cor:forbid}
Let integers $s,t\ge2$ be allowed to vary. Suppose that $G$ contains no $K_{s,t}$ with its $s$-vertex shore in $A$, and put
\[
 \theta=\frac{s-1}{2b}+\left(\frac{t-1}{2a}\right)^{1/s}.
\]
If $\theta\to0$, then
\begin{equation}\label{eq:forbid}
 \slx(G)\le(2+o(1))\frac{ab}{\log\min\{2ab,1/\theta\}}=o(ab).
\end{equation}
In particular $s$ may be fixed and $t=o(a)$ may grow, provided $b\to\infty$.
\end{corollary}
\begin{proof}
Fix $X\subseteq A$, $Y\subseteq B$ with $|X|\le2b$, $|Y|\le2a$. The empty cases are immediate. Otherwise, counting the $s$-subsets of $X$ in the neighbourhoods of vertices of $Y$ gives
\[
 \sum_{y\in Y}\binom{|N_G(y)\cap X|}{s}\le(t-1)\binom{|X|}{s}.
\]
For a nonnegative integer $d$, $s!\binom ds\ge[d-s+1]_+^s$. By convexity of $[z-s+1]_+^s$ and $s!\binom{|X|}{s}\le |X|^s$,
\[
 e_G(X,Y)\le(s-1)|Y|+(t-1)^{1/s}|X||Y|^{1-1/s}.
\]
Substitute $|X|\le2b$, $|Y|\le2a$ and divide by $4ab$ to get $\eta\le\theta$. Theorem~\ref{thm:sparse} gives \eqref{eq:forbid}.
\end{proof}

\subsection*{Asymmetric fixed-forbidden-subgraph bound}
For ordinary colouring, the next argument transfers Bi et al.'s maximum-degree bound \cite[Theorem 1.5]{bi} to the product $ab$, uniformly in $a/b$. The ingredient is a balanced partition into induced bipartite subgraphs; disjoint palettes then remain valid in $G$.
\begin{lemma}[Recursive neighbourhood balancing]\label{lem:balance}
Let a bipartite graph with shores $X,Y$ have side maximum degrees bounded by $u,v>0$, respectively, and let $k$ be a positive integer. Put $\mu=u/k$ and $L=\log(ev\mu)$, where $e$ denotes Euler's number. If $L\ge10$ and $\mu\ge10^4 L$, there is a partition of $Y$ into $k$ sets, allowing empty parts, such that every vertex of $X$ has at most $\mu+100\sqrt{\mu L}$ neighbours in each set.
\end{lemma}
\begin{proof}
For $j\ge1$ set $L_j=\log(ev\mu j)$ and $U_j=\mu j+100\sqrt{\mu jL_j}$. We have $u\le U_k$ and $U_j\le2\mu j$ because $L_j/j\le L_1$ for $j\ge1$. A current part intended to yield $j\ge2$ final sets, and with at most $U_j$ neighbours at every vertex of $X$, is split into parts for $j_1=\lfloor j/2\rfloor$ and $j_2=\lceil j/2\rceil$. Assign its vertices independently to the first part with probability $p=j_1/j$ and to the other part otherwise. For either child probability $p\in[1/3,2/3]$,
\[
 U_{pj}-pU_j=100\sqrt{\mu jL_j}\left(\sqrt{p(1+\log p/L_j)}-p\right)\ge5\sqrt{\mu jL_j}.
\]
For the last inequality use $L_j\ge10$, $\log p\ge-\log 3$ and the concavity in $p$ of $\sqrt{(1-\log3/10)p}-p$; both endpoints exceed $1/20$. The mean for a fixed vertex in either child is at most $pU_j\le2\mu j$. Bernstein's inequality for sums of independent Bernoulli variables bounds the probability of exceeding $U_{pj}$ by $\exp(-3L_j)$: with $z=5\sqrt{\mu jL_j}$, we have $z\le\mu j/20$ and $z^2/[2(2\mu j+z/3)]\ge3L_j$. The bad event for a vertex is the union of its two child violations and has probability at most $2e^{-3L_j}$. Each event shares a random label with at most $2\mu j v$ others, since only vertices sharing a neighbour in the current part can interact. The symmetric Lov\'asz local lemma \cite{as} applies because
\[
 e\,2e^{-3L_j}(2\mu jv+1)<1
\]
when $L_j\ge10$. Thus a successful split exists. Repeat on each child until $j=1$; the finite recursion maintains the required budgets and gives the asserted partition.
\end{proof}
\begin{theorem}[Fixed forbidden bipartite graph]\label{thm:fixed}
Let $F$ be any fixed bipartite graph, with $F$-free meaning that no subgraph is isomorphic to $F$. Along $F$-free bipartite graphs with $h=\min\{a,b\}\to\infty$,
\begin{equation}\label{eq:fixed}
 \scx(G)\le(1+o(1))\frac{ab}{\log h},
\end{equation}
where the error term is independent of $a/b$.
\end{theorem}
\begin{proof}
Assume $a\ge b=h$ and put $d=\lfloor b/\log b\rfloor$, $k_B=\lceil a/d\rceil$, $k_A=\lceil b/d\rceil$. Apply Lemma~\ref{lem:balance} to partition $B$ into $k_B$ parts. Its $\mu=a/k_B$ is between $d/(1+d/a)$ and $d$; hence it is asymptotic to $d$ and the hypotheses hold for all sufficiently large $b$, uniformly in $a\ge b$. Each part induces with $A$ a graph with left degree bounded by
\[
 D=\left\lceil d+100\sqrt{d\log(ebd)}\right\rceil,
\]
and right degree at most $b$. In each such graph apply the lemma with shores reversed to partition $A$ into $k_A$ parts (the partition may depend on the part of $B$). Here $u=b$, $v=D$, $\mu=b/k_A\sim d$, and $D\le b$ for sufficiently large $b$. Thus the resulting induced subgraphs all have maximum degree at most $D$. The estimates $D/d\to1$, $\log D/\log b\to1$ and $k_Ak_B\sim ab/d^2$ are uniform in the aspect ratio.

Choose a fixed $t\ge2$ such that $F$ embeds into $K_{t,t}$. Every induced piece is $K_{t,t}$-free, so Bi et al.'s theorem \cite[Theorem 1.5]{bi} gives at most $(1+o(1))D^2/\log D$ colours per piece. A colour class of an induced piece stays an induced matching in the full graph; all pieces partition the edge set and may use separate palettes. Summing the bounds over at most $k_Ak_B$ pieces proves \eqref{eq:fixed}. To use a common $D$ even for pieces of small maximum degree, take the maximum of the fixed-degree greedy bound for bounded degrees and the asymptotic bound for all larger degrees; monotonicity of $z^2/\log z$ for $z\ge2$ gives the stated uniform estimate.
\end{proof}

Theorem~\ref{thm:main} covers all biregular graphs of density strictly greater than $1/2$; the unrestricted finite product conjecture remains open. The list estimate and the ordinary fixed-forbidden estimate have distinct hypotheses; stars preclude a uniform strict product saving with no structural restriction when the smaller side degree is bounded.

\bigskip
\noindent\textbf{Funding.} Natural Science Foundation of Xinjiang Uygur Autonomous Region (2025D01C38) and National Natural Science Foundation of China (12461066).\\
\textbf{Competing interests.} The authors declare no competing interests.\\
\textbf{Data availability.} No external data or computational certificate is required for the proofs.
\end{document}